\documentclass[12pt]{article}
\usepackage[a4paper,margin=2.55cm]{geometry}
\usepackage{amsmath,amssymb,amsthm,mathtools,booktabs,array,enumitem}
\usepackage[colorlinks=true,linkcolor=blue!45!black,citecolor=blue!45!black,urlcolor=blue!45!black]{hyperref}
\usepackage{xcolor,microtype}
\allowdisplaybreaks[1]
\setlist[enumerate]{leftmargin=2.5em,itemsep=3pt,topsep=4pt}
\setlist[itemize]{leftmargin=2em,itemsep=3pt,topsep=4pt}
\theoremstyle{plain}
\newtheorem{theorem}{Theorem}[section]
\newtheorem{lemma}[theorem]{Lemma}
\newtheorem{proposition}[theorem]{Proposition}
\newtheorem{corollary}[theorem]{Corollary}
\theoremstyle{definition}

\theoremstyle{plain}
\newtheorem{conjecture}[theorem]{Conjecture}

\numberwithin{equation}{section}
\newcommand{\rk}{\rho}

\usepackage{titlesec}
\titleformat{\section}{\raggedright\normalsize\bfseries}{\thesection}{1em}{}
\titleformat{\subsection}{\raggedright\normalsize\bfseries}{\thesubsection}{1em}{}
\titleformat{\subsubsection}{\normalsize\bfseries}{\thesubsubsection}{1em}{}
\titlespacing*{\section}{0pt}{2.2ex plus .8ex minus .2ex}{1.2ex}
\titlespacing*{\subsection}{0pt}{1.8ex plus .6ex minus .2ex}{.8ex}
\makeatletter
\renewcommand{\maketitle}{%
  \begin{center}
    \vspace*{1.8em}
    {\LARGE\@title\par}
    \vspace{.4em}
    {\large\@author\par}
    {\large\@date\par}
  \end{center}
  \vspace{1.2em}}
\makeatother
\title{The Triangle Case of the
Balogh--Kostochka--Treglown Conjecture
and a Directed Extension}
\author{
Mingkai Li\footnote{
School of Mathematics, Shandong University,
Jinan 250100, China.
Email: \texttt{1272089829@qq.com}.
}
\qquad
Lin-Peng Zhang\footnote{
Corresponding author.
School of Mathematics, Shandong University,
Jinan 250100, China.
Email: \texttt{lpzhangmath@163.com}.
Supported by the National Natural Science Foundation
of China (No.~12601678), the China Postdoctoral
Science Foundation (No.~2025M783120), and the
Shandong Postdoctoral Science Foundation
(No.~SDZZ-ZR-202501340).
}
}
\date{}

\providecommand{\rk}{\rho}
\newcommand{\PP}{\mathcal P}
\newcommand{\TT}{\mathcal T}
\newcommand{\BB}{\mathcal B}

\begin{document}
\maketitle
\begin{abstract}
We settle the triangle case of a conjecture of Balogh,
Kostochka and Treglown on degree sequences that
guarantee a partition of a graph into cliques of a
given order. This is the first case beyond perfect
matchings.

More precisely, let \(m\) be a positive integer and let
\(G\) be a graph on \(3m\) vertices with degree sequence
\(d_1\le\cdots\le d_{3m}\). We prove that \(G\) contains
a triangle factor if \(d_i\ge m+i\) for every
\(1\le i<m\) and \(d_{m+1}\ge2m\).
These bounds are sharp.

We establish a stronger result for digraphs. The same
bounds on the nondecreasing sequence of dominant degrees
\(d^*(v)=\max\{d^+(v),d^-(v)\}\) guarantee a factor of
transitive triangles.

Our proof is purely combinatorial. We develop an exchange
argument for near-perfect tilings in which the first
exchange can be prescribed. By extending this exchange
to a rank-increasing chain and comparing the resulting
tiling with an extremal one, we obtain the exact
degree-sequence bounds for every \(m\ge1\).
\end{abstract}



\section{Introduction}\label{sec:introduction}

When can the vertices of a graph be partitioned into
cliques of order \(r\)? For a graph on \(n\) vertices
with \(r\mid n\), the Hajnal--Szemer\'edi theorem
guarantees such a partition when every vertex has
degree at least \((1-1/r)n\). In 2011, Balogh, Kostochka
and Treglown~\cite{BKT} conjectured that one can allow
some vertices to fall below this threshold, provided
that the smallest degrees satisfy suitable bounds.
For \(r=2\), their conjecture follows from a Hamilton
path criterion of Chv\'atal
(see~\cite[Theorem~6]{BKT}).
We settle the case \(r=3\) by proving a stronger result
for transitive triangle factors in digraphs.

\subsection{Perfect tilings in graphs}

Let \(F\) and \(G\) be finite simple graphs. An \(F\)-tiling in \(G\)
is a collection of pairwise vertex-disjoint copies of \(F\) in \(G\).
An \(F\)-tiling that covers \(V(G)\) is called a perfect \(F\)-tiling
or an \(F\)-factor. Write \(K_r\) for the complete graph on \(r\)
vertices. A \(K_2\)-factor is a perfect matching, and a \(K_3\)-factor
is a triangle factor. The existence of an \(F\)-factor requires
\(|V(F)|\mid |V(G)|\). Throughout this subsection, \(n=|V(G)|\),
\(d_G(v)\) denotes the degree of \(v\) in \(G\), and
\(d_1\le\cdots\le d_n\) is the nondecreasing degree sequence of \(G\).

Deciding whether a given graph has a triangle factor is NP-complete
by a theorem of Kirkpatrick and Hell~\cite{KH}. Graphs with the same
degree sequence can give different answers. For example, the cycle
\(C_6\) and the disjoint union of two triangles are both \(2\)-regular
on six vertices, but only the latter has a triangle factor. This
motivates the search for easily checked degree conditions that
guarantee a triangle factor in every graph satisfying them.

Dirac~\cite{Dirac} proved that every graph on \(n\ge3\) vertices with
minimum degree at least \(n/2\) contains a Hamilton cycle.
Conditions that impose a lower bound on the minimum degree
\(\delta(G)=d_1\) are called \emph{Dirac-type} conditions.
For a graph on \(3m\) vertices, Corr\'adi and Hajnal~\cite{CH} proved that the sharp minimum-degree threshold
for a triangle factor is \(2m\). 

\begin{theorem}[\cite{CH}]
Let \(m\) be a positive integer. Every graph \(G\) on \(3m\) vertices
with \(\delta(G)\ge 2m\) contains a triangle factor.
\end{theorem}

Hajnal and Szemer\'edi~\cite{HS} determined the corresponding threshold for
\(K_r\)-factors for every \(r\ge2\).

\begin{theorem}[\cite{HS}]
Let \(r\ge2\) be an integer dividing \(n\). Every graph \(G\) on \(n\)
vertices with \(\delta(G)\ge (1-1/r)n\) contains a \(K_r\)-factor.
\end{theorem}

For a fixed graph \(F\) with \(\chi(F)=r\ge2\), Alon and
Yuster~\cite{AY} proved that, for every \(\gamma>0\), minimum degree
at least \((1-1/r)n+\gamma n\) guarantees an \(F\)-factor whenever
\(n\) is sufficiently large and divisible by \(|V(F)|\).
Koml\'os, S\'ark\"ozy and Szemer\'edi~\cite{KSS} replaced \(\gamma n\)
by a constant depending only on \(F\). K\"uhn and Osthus~\cite{KO}
subsequently determined the minimum-degree threshold up to an additive
constant depending only on \(F\).

Ore's theorem~\cite{Ore} guarantees a Hamilton cycle in a graph on
\(n\ge3\) vertices if \(d_G(x)+d_G(y)\ge n\) for every pair of
distinct nonadjacent vertices \(x,y\). Such degree-sum conditions
are called \emph{Ore-type} conditions. For clique factors,
Kierstead and Kostochka~\cite{KK} proved that if \(r\ge2\) divides
\(n\), then the bound
\[
  d_G(x)+d_G(y)\ge 2(1-1/r)n-1
\]
on every such pair guarantees a \(K_r\)-factor. 

For general \(F\), K\"uhn, Osthus and Treglown~\cite{KOT} determined
the asymptotic Ore-type threshold for an \(F\)-factor. They also proved
the following degree-sum analogue of Koml\'os's theorem on
almost-perfect tilings~\cite{Komlos}. Here \(\chi_{\mathrm{cr}}(F)\)
is the critical chromatic number of \(F\). Writing \(h=|V(F)|\),
\(r=\chi(F)\ge2\), and \(\sigma(F)\) for the smallest size of a colour
class among all proper \(r\)-colourings of \(F\), we have
\[
  \chi_{\mathrm{cr}}(F)=\frac{(r-1)h}{h-\sigma(F)}.
\]

\begin{theorem}[K\"uhn--Osthus--Treglown {\cite[Theorem~4]{KOT}}]
\label{thm:intro-ore-tiling}
For every fixed graph \(F\) containing an edge and every \(\eta>0\),
there exists \(n_0=n_0(F,\eta)\) such that the following holds.
If \(n\ge n_0\) and
\[
  d_G(x)+d_G(y)\ge 2\bigl(1-1/\chi_{\mathrm{cr}}(F)\bigr)n
\]
for every pair of distinct nonadjacent vertices \(x,y\) of \(G\),
then \(G\) has an \(F\)-tiling covering at least \((1-\eta)n\) vertices.
\end{theorem}

Under the same degree-sum condition, Gao, Guo, Wang and
Zhang~\cite{GGWZ} reduced the number of uncovered vertices to a
constant depending only on \(F\), as Shokoufandeh and Zhao~\cite{SZ}
had done under the corresponding minimum-degree condition.

Ore-type conditions bound the degree sums of nonadjacent pairs.
A degree-sequence condition uses only the ordered degrees
\(d_1,\ldots,d_n\). Two classical theorems on Hamilton cycles
illustrate the distinction between P\'osa-type and Chv\'atal-type
conditions. For \(n\ge3\), a consequence of P\'osa's
theorem~\cite{Posa} is that \(G\) contains a Hamilton cycle if
\(d_i\ge i+1\) for every \(1\le i<n/2\).
Chv\'atal~\cite{Chvatal} proved that the same conclusion holds if,
for each such \(i\), either \(d_i\ge i+1\) or \(d_{n-i}\ge n-i\).
Thus a bound on a larger degree can compensate for a smaller degree
that falls below its prescribed bound. For triangle factors, the
corresponding question is how many degrees may fall below the
Corr\'adi--Hajnal threshold \(2n/3\), and how small those degrees may be.

Balogh, Kostochka and Treglown~\cite{BKT} proposed a P\'osa-type
strengthening of the Hajnal--Szemer\'edi theorem. For a graph on
\(n=rm\) vertices, their conjecture allows up to \(m\) vertices to
have degree below \((r-1)m\) and prescribes lower bounds on the
smallest degrees. 

\begin{conjecture}[Balogh--Kostochka--Treglown {\cite[Conjecture~7]{BKT}}]
\label{conj:intro-bkt}
Let \(r\ge2\) be an integer dividing \(n\). If
\[
  d_i\ge (r-2)n/r+i \quad (1\le i<n/r),
  \qquad d_{n/r+1}\ge (r-1)n/r,
\]
then \(G\) contains a \(K_r\)-factor.
\end{conjecture}

The endpoint condition allows as many as \(n/r\) vertices to have
degree below the Hajnal--Szemer\'edi threshold. The other inequalities
specify how small their degrees may be. Treglown proved the
following asymptotic form of Conjecture~\ref{conj:intro-bkt}.

\begin{theorem}[Treglown {\cite[Theorem~1.3]{Treglown}}]
\label{thm:intro-asym-clique}
For every integer \(r\ge2\) and every \(\gamma>0\), there exists
\(n_0=n_0(r,\gamma)\) such that, if \(n\ge n_0\), \(r\mid n\), and
\[
  d_i\ge (r-2)n/r+i+\gamma n\quad (1\le i<n/r),
\]
then \(G\) contains a \(K_r\)-factor.
\end{theorem}

In fact, Theorem~\ref{thm:intro-asym-clique} is the clique case of
Treglown's degree-sequence extension of the Alon--Yuster theorem,
which settles Conjecture~8 of~\cite{BKT}.

\begin{theorem}[Treglown {\cite[Theorem~1.5]{Treglown}}]
Let \(F\) be a fixed graph with \(r=\chi(F)\ge2\). For every
\(\gamma>0\), there exists \(n_0=n_0(F,\gamma)\) such that, if
\(n\ge n_0\), \(|V(F)|\mid n\), and
\[
  d_i\ge (r-2)n/r+i+\gamma n\quad (1\le i<n/r),
\]
then \(G\) contains an \(F\)-factor.
\end{theorem}

Hyde and Treglown~\cite{HT} later proved an asymptotic degree-sequence
analogue of the K\"uhn--Osthus theorem for general \(F\).
For triangles, the role of the term \(\gamma n\) is already visible
at \(d_m\). When \(n=3m\) and \(m\ge2\),
Theorem~\ref{thm:intro-asym-clique} requires
\(d_{m-1}\ge2m-1+\gamma n\), so \(d_m\ge d_{m-1}\ge2m\).
Hyde, Liu and Treglown~\cite[Theorem~1.4]{HLT} proved that
\(d_i\ge m+i\) for \(1\le i\le m\) guarantees a triangle tiling
covering at least \((1-\eta)3m\) vertices for every fixed \(\eta>0\)
and sufficiently large \(m\). Their condition also requires
\(d_m\ge2m\). Conjecture~\ref{conj:intro-bkt} allows \(d_m=2m-1\)
and asks for a tiling that covers every vertex.

Balogh, Kostochka and Treglown proved an exact case of
Conjecture~\ref{conj:intro-bkt} by imposing a local restriction on
vertices below the Hajnal--Szemer\'edi threshold.

\begin{theorem}[Balogh--Kostochka--Treglown {\cite[Theorem~18]{BKT}}]
Suppose that \(G\) satisfies the hypotheses of
Conjecture~\ref{conj:intro-bkt}. If no vertex of degree less than
\((r-1)n/r\) belongs to a copy of \(K_{r+1}\), then \(G\) contains
a \(K_r\)-factor.
\end{theorem}

For \(r=3\), this restriction says that no vertex of degree less
than \(2m\) lies in a copy of \(K_4\). Our first main theorem
removes this restriction and establishes the triangle case of
Conjecture~\ref{conj:intro-bkt} for every \(m\ge1\).

\begin{theorem}
\label{thm:intro-triangle-factor}
Let \(m\) be a positive integer, and let \(G\) be a graph on \(3m\)
vertices with nondecreasing degree sequence \(d_1\le\cdots\le d_{3m}\).
If
\[
  d_i\ge m+i\quad (1\le i<m), \qquad d_{m+1}\ge2m,
\]
then \(G\) contains a triangle factor.
\end{theorem}

The complete tripartite graph \(K_{m+1,m,m-1}\), for \(m\ge2\),
shows why the bound at \(m+1\) is needed. Its smallest \(m+1\) degrees
are all \(2m-1\), so it satisfies every inequality with \(i<m\) and
misses the bound on \(d_{m+1}\) by one. Each triangle uses exactly one
vertex of the largest part, so \(m\) disjoint triangles cannot cover
that part. As recalled in Section~2.1, the constructions
in~\cite[Proposition~17]{BKT} show that each bound with \(i<m\) is
also sharp when the other bounds are kept fixed.

Balogh, Kostochka and Treglown also asked whether larger degrees can
compensate when some of the lower bounds in
Theorem~\ref{thm:intro-triangle-factor} fail
(see Question~19 in the preprint version of~\cite{BKT},
arXiv:1110.3490v2). For triangles, their question is whether a graph
on \(3m\) vertices has a triangle factor whenever, for each
\(1\le i\le m\),
\[
  d_i\ge m+i \qquad\text{or}\qquad d_{3m-2i+1}\ge 3m-i.
\]
At \(i=m\), this reduces to \(d_{m+1}\ge2m\), since
\(d_m\le d_{m+1}\). Theorem~\ref{thm:intro-triangle-factor}
settles the case in which \(d_i\ge m+i\) for every \(i<m\).
The Chv\'atal-type question also allows \(d_i<m+i\) at an index
\(i<m\), provided that at least \(2i\) vertices have degree at least
\(3m-i\) for each such index.

\subsection{Perfect tilings in digraphs}\label{sec:directed-tilings}

Our second main result shows that the degree bounds in
Theorem~\ref{thm:intro-triangle-factor}, when imposed on the dominant
degrees of a digraph, guarantee a factor of transitive triangles.
As a consequence, the smallest integer that can replace the linear
error term in Treglown's degree-sequence theorem for transitive
triangles is \(1\).

Our digraphs have no loops and at most one arc in each direction
between any two vertices. Let \(T_r\) denote the transitive tournament
on vertices \(w_1,\ldots,w_r\), with arcs \(w_iw_j\) for \(i<j\).
Thus \(T_3\) is the triangle with arcs \(xy,xz,yz\). A \(T_r\)-factor
in a digraph \(G\) is a collection of vertex-disjoint copies of \(T_r\)
covering \(V(G)\). We take copies as subdigraphs, so additional arcs
among their vertices are allowed.

For \(v\in V(G)\), write \(d^+(v)\) and \(d^-(v)\) for its outdegree
and indegree. Following Treglown~\cite{Treglown}, we call
\[
  d^*(v)=\max\{d^+(v),d^-(v)\}
\]
the \emph{dominant degree} of \(v\). The dominant degree sequence
\(d_1^*\le\cdots\le d_n^*\) is obtained by ordering these values,
where \(n=|V(G)|\). The choice of direction is made separately at
each vertex. In a transitive triangle, a vertex can serve as the
source if two of its outneighbours are joined by an arc, or as the
sink if two of its inneighbours are joined by an arc.

Write \(\delta^+(G)\) and \(\delta^-(G)\) for the minimum outdegree
and indegree, and let
\(\delta^0(G)=\min\{\delta^+(G),\delta^-(G)\}\) denote the minimum
semidegree. We also write
\[
  \delta_{\mathrm{tot}}(G)=\min_{v\in V(G)}\bigl(d^+(v)+d^-(v)\bigr),
  \qquad
  \delta^*(G)=\min_{v\in V(G)}d^*(v)=d_1^*.
\]
For \(r\ge2\) and \(r\mid n\), Czygrinow, DeBiasio, Kierstead and
Molla~\cite{CDKM} proved that each of the bounds
\(\delta^+(G)\ge(1-1/r)n\) and
\(\delta_{\mathrm{tot}}(G)\ge2(1-1/r)n-1\) suffices for a
\(T_r\)-factor. Reversing all arcs gives the corresponding
minimum-indegree result. For every tournament \(T\) on \(r\ge3\)
vertices, Treglown~\cite[Theorem~1.3]{DirectedHS} proved that
\(\delta^0(G)\ge(1-1/r)n\) guarantees a \(T\)-factor whenever \(n\)
is sufficiently large and divisible by \(r\).

For transitive triangles, Treglown~\cite[Theorem~4.1]{DirectedHS}
proved that \(\delta^*(G)\ge2m\) guarantees a \(T_3\)-factor in every
digraph on \(3m\) vertices. For general \(r\), the same paper
established the following asymptotic result.

\begin{theorem}[Treglown {\cite[Theorem~1.6]{DirectedHS}}]
For every integer \(r\ge3\) and every \(\gamma>0\), there exists
\(n_0=n_0(r,\gamma)\) such that every digraph \(G\) on \(n\ge n_0\)
vertices with \(r\mid n\) and
\[
  \delta^*(G)\ge (1-1/r+\gamma)n
\]
contains a \(T_r\)-factor.
\end{theorem}

Chang, DeBiasio, Kierstead, Wei and Yan~\cite[Theorem~1.4]{CDKWY}
subsequently proved that \(\delta^*(G)\ge(1-1/r)n\) suffices for
every \(r\ge2\) and every \(n\) divisible by \(r\).
For triangles, the degree-sequence question is how many vertices
may have dominant degree below \(2n/3\), and how small their
dominant degrees may be. Treglown obtained the following result
for \(T_r\)-factors.

\begin{theorem}[Treglown {\cite[Theorem~1.6]{Treglown}}]
\label{thm:intro-asym-directed}
For every integer \(r\ge2\) and every \(\gamma>0\), there exists
\(n_0=n_0(r,\gamma)\) such that the following holds.
Let \(G\) be a digraph on \(n\ge n_0\) vertices, where \(r\mid n\),
with dominant degree sequence \(d_1^*\le\cdots\le d_n^*\). If
\[
  d_i^*\ge (r-2)n/r+i+\gamma n
  \qquad (1\le i<n/r),
\]
then \(G\) contains a \(T_r\)-factor.
\end{theorem}

For \(r=3\) and \(n=3m\), this theorem requires
\(d_i^*\ge m+i+\gamma n\) for \(1\le i<m\).
Treglown~\cite[discussion following Theorem~1.6]{Treglown} asked
whether the term \(\gamma n\) could be replaced by an additive
constant. Our main result for digraphs gives the exact bounds
\(m+i\) at the lower indices together with an endpoint condition
at \(m+1\), just as in Theorem~\ref{thm:intro-triangle-factor}.

\begin{theorem}
\label{thm:intro-transitive-factor}
Let \(m\) be a positive integer, and let \(G\) be a digraph on \(3m\)
vertices with dominant degree sequence
\(d_1^*\le\cdots\le d_{3m}^*\). If
\[
  d_i^*\ge m+i \quad (1\le i<m),
  \qquad d_{m+1}^*\ge2m,
\]
then \(G\) contains a \(T_3\)-factor.
\end{theorem}

The endpoint allows up to \(m\) vertices to have dominant degree
below \(2m\). In particular, when \(m\ge2\), the theorem allows
\(d_m^*=2m-1\). If only the indices \(i<m\) are used, as in
Treglown's question, the following consequence gives the optimal
integer constant.

\medskip
\noindent\textbf{Corollary.}
\emph{Let \(m\ge2\), and let \(G\) be a digraph on \(3m\) vertices.
If its dominant degree sequence satisfies
\[
  d_i^*\ge m+i+1 \qquad (1\le i<m),
\]
then \(G\) contains a \(T_3\)-factor. The additive constant \(1\)
is the smallest integer for which this conclusion holds for every
\(m\ge2\).}

\begin{proof}
Taking \(i=m-1\) gives \(d_{m-1}^*\ge2m\), so
\(d_{m+1}^*\ge2m\) by monotonicity.
Theorem~\ref{thm:intro-transitive-factor} now gives a \(T_3\)-factor.

For sharpness, fix \(m\ge2\) and replace every edge of
\(K_{m+1,m,m-1}\) by two opposite arcs. The \(m+1\) vertices in
the largest part each have dominant degree \(2m-1\), and every
other vertex has larger dominant degree. Hence
\(d_i^*\ge m+i\) for every \(1\le i<m\), while
\(d_{m+1}^*=2m-1\). Each copy of \(T_3\) uses exactly one vertex
from each part, so \(m\) such copies cannot cover the largest part.
Thus the constant \(0\), and consequently every smaller integer,
fails for every \(m\ge2\).
\end{proof}

When \(m=1\), the corollary's index range is empty, whereas the
endpoint condition in Theorem~\ref{thm:intro-transitive-factor}
still applies.

We prove Theorem~\ref{thm:intro-transitive-factor} in Sections~2--4.
The undirected result follows from it by the following reduction.

\begin{proof}[Proof of Theorem~\ref{thm:intro-triangle-factor}]
Let \(G\) satisfy the hypotheses of Theorem~\ref{thm:intro-triangle-factor}.
Replace each edge \(uv\) of \(G\) by the two arcs \(uv\) and \(vu\)
to obtain a digraph \(\widehat G\). For every vertex \(v\),
$d_{\widehat G}^+(v)=d_{\widehat G}^-(v)=d_G(v)$.
Thus the dominant degree sequence of \(\widehat G\) is the degree
sequence of \(G\). Theorem~\ref{thm:intro-transitive-factor} gives
a \(T_3\)-factor in \(\widehat G\). Each of its triples spans a
triangle in \(G\), so these triples form a triangle factor in \(G\).
\end{proof}

\subsection{Organisation of the paper}

In Section~\ref{sec:notation}, we show that the degree
bounds are sharp, fix a direction at each vertex and
outline the proof of
Theorem~\ref{thm:intro-transitive-factor}.

In Section~\ref{sec:lemmas}, we show that the
arc-maximal counterexample chosen in
Section~\ref{sec:notation} admits a tiling by
transitive triangles covering all but three vertices.
All three uncovered vertices have high degree, and
one of them can replace any vertex of a particular
triangle whose vertices all have low degree.

In Section~\ref{sec:chains}, we apply this result to
an extremal tiling. After a preparatory exchange, we
prescribe the first step of a rank-increasing exchange
chain. Comparing the terminal tiling with the original
extremal tiling yields the required contradiction.

Section~\ref{sec:conclusion} discusses extensions to
larger cliques and the problem of finding a triangle
factor in polynomial time under the hypotheses of
Theorem~\ref{thm:intro-triangle-factor}.

\section{Setup and proof strategy}\label{sec:notation}

We first show that each degree bound in Theorems~\ref{thm:intro-triangle-factor}
and~\ref{thm:intro-transitive-factor} is sharp when the other bounds are kept fixed.
We then turn to the proof of Theorem~\ref{thm:intro-transitive-factor}, where we fix
the direction in which each vertex degree is counted and use the
corresponding neighbourhoods to find exchanges in a near-perfect tiling.

\subsection{Sharpness of the degree-sequence conditions}\label{sec:sharpness}

For the endpoint bound, let $m\ge2$ and consider the complete tripartite
graph $K_{m+1,m,m-1}$. Its smallest $m+1$ degrees are all $2m-1$,
so it satisfies $d_i\ge m+i$ for every $1\le i<m$, while
$d_{m+1}=2m-1$. Every triangle meets the largest part in exactly one
vertex, so $m$ disjoint triangles cannot cover its $m+1$ vertices.
This is the graph $T^*(3m,3)$ described after Proposition~17
in~\cite{BKT}. When $m=1$, the three-vertex path has $d_2=1$ and
no triangle, so the endpoint bound is sharp in this case as well.

For a bound at a lower index, fix $1\le k<m$. With $n=3m$ and $r=3$,
the construction in~\cite[Proposition~17]{BKT} gives a graph with
no triangle factor whose degree sequence satisfies
\[
  d_1=\cdots=d_k=m+k-1,\qquad
  d_{k+1}=\cdots=d_{m+k}=2m.
\]
In particular, $d_{m+1}=2m$, and among the inequalities
$d_i\ge m+i$ for $1\le i<m$, only the one at $i=k$ fails, by one.

To obtain the corresponding examples for Theorem~\ref{thm:intro-transitive-factor},
replace every edge of each graph by a pair of opposite arcs. At each
vertex, both the indegree and the outdegree equal its degree in the
original graph, so the dominant degree sequence is unchanged.
A $T_3$-factor in the resulting digraph would give a triangle factor
in the original graph by forgetting the orientations.

\subsection{Reduction to fixed directions}\label{sec:fixed-directions}

For the exchange arguments, we pass to a spanning subdigraph that
preserves the dominant degree of every vertex and in which each arc
contributes to the chosen degree of at least one of its endpoints.

Let $G_0$ satisfy the hypotheses of Theorem~\ref{thm:intro-transitive-factor}.
For each vertex $v$, fix a sign $\sigma(v)\in\{+,-\}$ so that the
degree of $v$ in the chosen direction equals $d^*_{G_0}(v)$.
If the indegree and outdegree of $v$ are equal, either sign may be
chosen. Put
\[
  V_+=\{v\in V(G_0):\sigma(v)=+\},\qquad
  V_-=\{v\in V(G_0):\sigma(v)=-\}.
\]
Thus vertices in $V_+$ count their outneighbours, and vertices in
$V_-$ count their inneighbours.
An arc from $V_-$ to $V_+$ contributes to neither chosen degree,
since its tail counts incoming arcs and its head counts outgoing arcs.
Deleting all such arcs gives a spanning subdigraph $G_1$ with the
same chosen degrees in which every remaining arc is counted at one
or both endpoints.

Since we shall later add arcs while keeping the chosen directions
fixed, we introduce notation for any digraph $G$ on $V(G_0)$ with
no arcs from $V_-$ to $V_+$. Write $N^+(v)$ and $N^-(v)$ for the
outneighbourhood and inneighbourhood of $v$ in $G$. For $v\in V(G)$
and $S\subseteq V(G)$, put
\[
  M(v)=
  \begin{cases}
    N^+(v), & \sigma(v)=+,\\
    N^-(v), & \sigma(v)=-,
  \end{cases}
  \qquad b(v)=|M(v)|,\qquad b(v,S)=|M(v)\cap S|.
\]
When $b(v,S)=0$, arcs in the other direction may still join $v$ to $S$.

Throughout the proof, a tile is a set of three vertices spanning a
copy of $T_3$ as a subdigraph. Two distinct vertices are adjacent in
the underlying graph if at least one arc joins them in either
direction. For any two adjacent vertices $x,y$, we have
\begin{equation}\label{d:eq:compat}
  y\in M(x)\quad\text{or}\quad x\in M(y).
\end{equation}
To see~\eqref{d:eq:compat}, choose an arc joining $x$ and $y$ and,
after interchanging their names if necessary, suppose that it is
directed from $x$ to $y$. If $x\in V_+$, then $x$ counts its
outneighbours, so $y\in M(x)$. If $x\in V_-$, then $y$ must also
lie in $V_-$, since $G$ has no arcs from $V_-$ to $V_+$. Thus $y$
counts its inneighbours, so $x\in M(y)$.

It suffices to prove the following fixed-direction assertion. Suppose
that the chosen degrees of $G$, arranged as $b_1\le\cdots\le b_{3m}$,
satisfy
\[
  b_i\ge m+i\quad(1\le i<m),\qquad b_{m+1}\ge2m.
\]
Then $G$ contains a $T_3$-factor. Indeed, in $G_1$ we have
$b_{G_1}(v)=d^*_{G_0}(v)$ for every vertex $v$, so the hypotheses of
Theorem~\ref{thm:intro-transitive-factor} give precisely these bounds for $G_1$.
A $T_3$-factor in $G_1$ is also a $T_3$-factor in $G_0$.

\subsection{Proof strategy}\label{sec:outline}

Suppose first that $m=1$. The digraph has three vertices, and the
endpoint bound $b_2\ge2$ guarantees that at least two of them have
chosen degree $2$. Choose two such vertices $x$ and $y$, and let
$z$ be the remaining vertex. Since $b(x)=2$, both $y$ and $z$ lie
in $M(x)$, so $x$ sends arcs to both of them or receives arcs from
both of them. Since $b(y)=2$, we also have $z\in M(y)$, so an arc
joins $y$ and $z$. These three arcs form a copy of $T_3$ covering
all three vertices.

We may therefore assume that $m\ge2$. Suppose, for a contradiction,
that there exists a digraph satisfying the fixed-direction hypotheses
but containing no $T_3$-factor. Fix the vertex set and the signs of
such a counterexample. Among all counterexamples on this vertex set
with these signs, choose $G$ with as many arcs as possible. We use
this choice to show that $G$ contains $m-1$ vertex-disjoint copies
of $T_3$.

Call an arc \emph{allowed} if its endpoints lie in the same class or
if it is directed from $V_+$ to $V_-$. If $e$ is a missing allowed
arc, then $G+e$ still has no arcs from $V_-$ to $V_+$. Moreover,
adding $e$ cannot decrease any chosen degree, so both bounds on the
sorted chosen degrees remain valid. If $G+e$ had no $T_3$-factor,
it would therefore be a counterexample with more arcs than $G$.
Thus $G+e$ has a $T_3$-factor for every missing allowed arc $e$.

At least one allowed arc is missing from $G$. To see this, suppose
that every allowed arc is present. Order the vertices as
$w_1,\ldots,w_{3m}$, placing all vertices of $V_+$ before those
of $V_-$. For $i<j$, the vertices $w_i,w_j$ either belong to the
same class or satisfy $w_i\in V_+$ and $w_j\in V_-$. In either case
the arc $w_i\to w_j$ is allowed and hence present. Thus each triple
\[
  \{w_{3k-2},w_{3k-1},w_{3k}\},\qquad 1\le k\le m,
\]
contains all three forward arcs and therefore spans a copy of $T_3$.
These $m$ triples partition $V(G)$, giving a $T_3$-factor in $G$,
contrary to our assumption. 

Choose a missing allowed arc $e$ and
take a $T_3$-factor in $G+e$. Exactly one copy in this factor uses
$e$, since the copies are vertex-disjoint and $G$ itself has no
$T_3$-factor. Removing that copy leaves $m-1$ vertex-disjoint copies
of $T_3$ in $G$. We call a tiling of this size a \emph{near-perfect
tiling} and write $U(\PP)$ for the set of three vertices left
uncovered by such a tiling $\PP$.

Fix a near-perfect tiling $\PP$ with $U(\PP)=\{x,p,q\}$, and let
$Q=\{a,b,y\}$ be a tile of $\PP$. To insert $x$ into $Q$ and
release $y$, we need the triple $\{x,a,b\}$ to span a copy of $T_3$.
We shall use the following two criteria, stated for three distinct
vertices $u,v,w$ of $G$.
\begin{enumerate}[label=(\roman*)]
\item If $v,w\in M(u)$ and $v,w$ are adjacent, then $u,v,w$ span
      a copy of $T_3$ with $u$ as a source or sink.
\item If $u,v$ are adjacent and $w\in M(u)\cap M(v)$, then $u,v,w$
      span a copy of $T_3$. Indeed, by~\eqref{d:eq:compat}, we may
      assume by symmetry that $v\in M(u)$. Then $v,w\in M(u)$,
      and $w\in M(v)$ ensures that $v,w$ are adjacent, so (i) applies.
\end{enumerate}
Returning to $Q$, its vertices $a$ and $b$ are adjacent. Thus, if
$a,b\in M(x)$, criterion~(i) allows us to replace $Q$ by
$\{x,a,b\}$. We call this operation an \emph{exchange} that inserts
$x$ and releases $y$. The uncovered set changes from $\{x,p,q\}$
to $\{y,p,q\}$.

Our first aim is to find a near-perfect tiling whose three uncovered
vertices all have chosen degree at least $2m$. We shall keep two of
these vertices uncovered and use the third to release a low-degree
vertex from a tile. Put
\[
  D=\{v\in V(G):b(v)<2m\},\qquad H=V(G)\setminus D.
\]
We call the vertices in $D$ low-degree and those in $H$ high-degree.

Order the vertices so that $b(v_1)\le\cdots\le b(v_{3m})$, fixing the
order among vertices of equal chosen degree, and put $\rk(v_i)=i$.
Choose a near-perfect tiling $\PP$ maximizing the sum of the ranks
of its three uncovered vertices. An exchange that inserts $x$ and
releases $y$ is \emph{rank-increasing} if $\rk(y)>\rk(x)$. Suppose that $x=v_k$ is uncovered, and write $U(\PP)=\{x,p,q\}$. If inserting $x$ into a tile releases a vertex $y$, then the new
uncovered set is $\{y,p,q\}$. If $y$ had larger rank than $x$, this
new tiling would have a larger sum of uncovered ranks, contrary to
the choice of $\PP$. Thus every vertex that can be released by
inserting $v_k$ lies among $v_1,\ldots,v_{k-1}$. In particular,
there are at most $k-1$ such vertices. Lemma~\ref{d:lem:high}
combines this bound with the degree assumptions to show that every
vertex of rank less than $m$ is covered.

The endpoint bound $b(v_{m+1})\ge2m$ places every vertex of rank
greater than $m$ in $H$. If $v_m\in H$, we already have
$U(\PP)\subseteq H$. If $v_m\in D$, then
$b(v_m)\ge b(v_{m-1})\ge2m-1$, so $b(v_m)=2m-1$ and
\begin{equation}\label{d:eq:rankm}
  D=\{v_1,\ldots,v_m\}.
\end{equation}
In this case only $v_m$ could still be an uncovered low-degree
vertex. The boundary argument in Lemma~\ref{d:lem:high} shows that
$v_m$ is covered as well. This gives $U(\PP)\subseteq H$ in both
cases.

We now choose among the near-perfect tilings with $U(\PP)\subseteq H$.
For any near-perfect tiling $\PP$, write
\[
  \BB(\PP)=\{Q\in\PP:Q\subseteq D\},\qquad
  t(\PP)=|\BB(\PP)|,\qquad
  \Psi(\PP)=\sum_{Q\in\BB(\PP)}\max_{v\in Q}\rk(v).
\]
First minimize $t(\PP)$ over the tilings with $U(\PP)\subseteq H$,
and denote this minimum by $t^*$. Among those with $t(\PP)=t^*$,
maximize $\Psi(\PP)$ and denote its value by $\Psi^*$.

Lemma~\ref{d:lem:structure} allows us to choose a tiling $\PP$
attaining both extrema with a tile $R\subseteq D$ and an uncovered
vertex $u$ such that $R\subseteq M(u)$. Insert $u$ into $R$ and
release its highest-ranked vertex $x_0$. Write $\TT_0$ for the new
tiling and $C=(R\setminus\{x_0\})\cup\{u\}$ for the new tile.
Since $R$ contributed $\rk(x_0)$ to the rank sum and $C$ contains
a vertex of $H$, we have
\[
  t(\TT_0)=t^*-1,\qquad \Psi(\TT_0)=\Psi^*-\rk(x_0).
\]
The uncovered vertices are now $x_0\in D$ and two vertices $p,q\in H$.

The degree count in Lemma~\ref{d:lem:count} yields a tile
$Q=\{a,b,y\}$ outside $C$ into which we can insert $x_0$ and
release $y$, with both $y$ and $a$ ranked above $x_0$. Thus this
exchange releases a vertex of larger rank and also retains one,
namely $a$. Prescribe this particular exchange as the first step.
If $y\in H$, the chain ends at once. If $y\in D$, insert $y$ into
a tile and release a vertex of still larger rank. By
Corollary~\ref{d:cor:chain}, this process continues until a vertex
of $H$ is released, with $C$ intact and $p,q$ uncovered throughout.
Since Corollary~\ref{d:cor:chain} allows us to prescribe the first
exchange, we may start the chain with the particular exchange
supplied by Lemma~\ref{d:lem:count}. Comparing the terminal tiling
with the extremal tiling $\PP$ then constrains the ranks of the two
vertices retained in that first exchange.

Let $\TT_\ell$ be the terminal tiling. All three uncovered vertices
now lie in $H$. The intermediate exchanges preserve $t$, and the
last exchange can increase it by at most one. Since the chain
started with $t^*-1$ tiles contained in $D$, minimality of $t^*$
forces $t(\TT_\ell)=t^*$. The terminal tiling therefore belongs to
the family over which $\Psi^*$ was maximized, giving
$\Psi(\TT_\ell)\le\Psi^*$.

On the other hand, the rank comparison in the proof of
Lemma~\ref{lem:abstract-rigidity} gives
\[
  \Psi(\TT_\ell)\ge \Psi(\TT_0)+\rk(x_0)=\Psi^*,
\]
with strict inequality if the first exchange retains a vertex ranked
above $x_0$. Our prescribed first exchange retains precisely such a
vertex, namely $a$. It follows that $\Psi(\TT_\ell)>\Psi^*$,
contradicting the extremal choice of $\PP$. This is the restriction
on the first exchange formalized in Proposition~\ref{d:prop:rigid}
and used to complete the proof in Section~\ref{sec:chains}.

\section{The structure of near-perfect tilings}\label{sec:lemmas}

We work in the fixed counterexample $G$ from Section~\ref{sec:notation}.
Our goal is to find a near-perfect tiling in which all three uncovered
vertices lie in $H$ and one of them can replace the highest-ranked
vertex of an all-low-degree triangle. This exchange prepares the
starting tiling for the chain in Section~\ref{sec:chains}.

Recall that $M(v)$ is the neighbourhood of $v$ in its chosen direction,
$b(v)=|M(v)|$, and $b(v,S)=|M(v)\cap S|$ for $S\subseteq V(G)$.
The low-degree vertices form the set $D=\{v:b(v)<2m\}$, and
$H=V(G)\setminus D$. We write $\rk(v)$ for the rank of $v$ in the
fixed nondecreasing ordering of the chosen degrees.

For a near-perfect tiling $\PP$, let $U(\PP)$ denote its set of three
uncovered vertices. Recall that
 $\BB(\PP)=\{Q\in\PP:Q\subseteq D\}$,
 $t(\PP)=|\BB(\PP)|$,
 and $\Psi(\PP)=\sum_{Q\in\BB(\PP)}\max_{v\in Q}\rk(v)$.
Thus each all-low-degree triangle contributes one to $t(\PP)$ and
the rank of its highest-ranked vertex to $\Psi(\PP)$. Keeping the
collection $\BB(\PP)$ fixed therefore preserves both quantities.

\subsection{Local exchanges and high-degree uncovered vertices}

Our first goal is to find a near-perfect tiling that covers every
vertex of $D$. Let $Q$ be a triangle of a near-perfect tiling $\PP$.
If $Q$ and the three uncovered vertices could be covered by two
vertex-disjoint copies of $T_3$, then these copies, together with
the remaining triangles of $\PP$, would form a $T_3$-factor.
This observation restricts how the chosen neighbourhoods of the
uncovered vertices can meet $Q$.

\begin{lemma}\label{d:lem:six}
Let $\PP$ be a near-perfect tiling with $U(\PP)=\{c,a_1,a_2\}$, where
$c$ is adjacent to both $a_1$ and $a_2$. For every $Q\in\PP$ with
$b(c,Q)>0$, we have $b(a_1,Q)+b(a_2,Q)\le4$. If $M(c)$ meets every
triangle of $\PP$, then $b(a_1)+b(a_2)\le4m-2$.
\end{lemma}

\begin{proof}
Write $U=U(\PP)$. Suppose that some $Q\in\PP$ satisfies $b(c,Q)>0$
and $b(a_1,Q)+b(a_2,Q)\ge5$. After interchanging $a_1$ and $a_2$ if
necessary, we have $Q\subseteq M(a_1)$ and $b(a_2,Q)\ge2$.
Choose $w\in Q\cap M(c)$. If $w\in M(a_2)$, then $\{c,a_2,w\}$
contains a $T_3$ by criterion~\textup{(ii)} of
Section~\ref{sec:notation}, and $\{a_1\}\cup(Q\setminus\{w\})$
contains a $T_3$ by criterion~\textup{(i)}. If $w\notin M(a_2)$,
then $Q\setminus\{w\}\subseteq M(a_2)$, and the same criteria give
a $T_3$ on each of $\{c,a_1,w\}$ and $\{a_2\}\cup(Q\setminus\{w\})$.
In either case these two triangles cover $U\cup Q$ and, together with
the remaining triangles of $\PP$, form a $T_3$-factor. This proves the
first assertion.

For $i\in\{1,2\}$, the two vertices of $U\setminus\{a_i\}$ are
adjacent. If both belonged to $M(a_i)$, then $U$ would contain a
$T_3$ by \textup{(i)}, again giving a factor. Thus $b(a_i,U)\le1$.
If $M(c)$ meets every triangle of $\PP$, summing the first bound
over its $m-1$ triangles gives
\[
 b(a_1)+b(a_2)\le 2+4(m-1)=4m-2. \qedhere
\]
\end{proof}

The second assertion of Lemma~\ref{d:lem:six} assumes that $M(c)$
meets every tiled triangle. We next consider what happens when it
misses exactly one.

\begin{lemma}\label{d:lem:exception}
Let $\PP$ be a near-perfect tiling with $U(\PP)=\{c,a_1,a_2\}$, where
$c$ is adjacent to both $a_1$ and $a_2$. Suppose that $a_1,a_2\in H$
and $b(c)\ge2m-1$. If exactly one triangle $R\in\PP$ satisfies
$b(c,R)=0$, then $R\subseteq D$.
\end{lemma}

\begin{proof}
Put $U=U(\PP)$. As in the proof of Lemma~\ref{d:lem:six},
$b(a_i,U)\le1$ for $i\in\{1,2\}$. Each triangle other than $R$
contributes at most $4$ to $b(a_1)+b(a_2)$ by that lemma, and $R$
contributes at most $6$. Since $a_1,a_2\in H$, we obtain
\[
 4m\le b(a_1)+b(a_2)\le 2+6+4(m-2)=4m.
\]
Equality forces $R\subseteq M(a_1)\cap M(a_2)$ and
$b(a_1,Q)+b(a_2,Q)=4$ for every $Q\in\PP\setminus\{R\}$.
In particular, $M(a_2)$ meets every such $Q$.

Suppose that $y\in R\cap H$. Insert $a_1$ into $R$ and release $y$.
The new uncovered set is $\{c,a_2,y\}$. The vertex $a_2$ is adjacent
to $c$ by hypothesis and to $y$ because $y\in M(a_2)$. Its chosen
neighbourhood meets every unchanged triangle and contains both retained
vertices of the modified triangle. Applying Lemma~\ref{d:lem:six} to
the new tiling with centre $a_2$ gives
\[
 4m-1\le b(c)+b(y)\le4m-2,
\]
a contradiction. Hence $R\subseteq D$.
\end{proof}

This exceptional case will arise in the proof of
Lemma~\ref{d:lem:count} in Section~\ref{sec:chains}. To cover $D$,
we now combine Lemma~\ref{d:lem:six} with a choice of tiling that
maximizes the sum of the ranks of its uncovered vertices.

\begin{lemma}\label{d:lem:high}
There is a near-perfect tiling $\PP$ with $U(\PP)\subseteq H$.
\end{lemma}

\begin{proof}
Choose a near-perfect tiling $\PP$ maximizing
$\sum_{u\in U(\PP)}\rk(u)$, and put $U=U(\PP)$. Fix $x=v_k\in U$
and write
\[
 e=b(x,U),\qquad
 n_j=|\{Q\in\PP:b(x,Q)=j\}|\quad(0\le j\le3).
\]
If inserting $x$ into a triangle releases $y$, then the sum of the
uncovered ranks changes by $\rk(y)-k$. By maximality, every vertex
that can be released in this way has rank less than $k$. When
$b(x,Q)=2$, the unique vertex of $Q\setminus M(x)$ can be released.
When $b(x,Q)=3$, any vertex of $Q$ can be released. Since the
triangles are disjoint, this accounts for $n_2+3n_3$ distinct
vertices of rank less than $k$. Thus $n_2+3n_3\le k-1$. Using
$n_0+n_1+n_2+n_3=m-1$, we obtain
\begin{align}
 b(x)
 &=e+n_1+2n_2+3n_3 \notag\\
 &=e+(m-1)+(n_2+3n_3)-n_0-n_3 \notag\\
 &\le m+k+e-2-n_0-n_3. \label{d:eq:rankbound}
\end{align}

We first show that every vertex of rank less than $m$ is covered.
Suppose that $k<m$. Then $b(x)\ge m+k$, so \eqref{d:eq:rankbound}
and $e\le2$ force $e=2$ and $n_0=n_3=0$. Write $p,q$ for the other
two uncovered vertices. Both belong to $M(x)$, so they must be
nonadjacent, for otherwise $U$ would contain a $T_3$ by \textup{(i)}.
It follows that $b(p,U),b(q,U)\le1$. The same argument using
\eqref{d:eq:rankbound} applies to each uncovered vertex of rank less
than $m$ and forces it to have two chosen neighbours in $U$. Thus
$p$ and $q$ both have rank at least $m$. Their ranks are distinct, so
\[
 b(p)+b(q)\ge b(v_m)+b(v_{m+1})\ge4m-1.
\]
Yet $n_0=0$, so Lemma~\ref{d:lem:six} with centre $x$ gives
$b(p)+b(q)\le4m-2$. This contradiction proves the claim.

If $v_m\in H$, every vertex of $D$ has rank less than $m$ and is
therefore covered. Now suppose that $v_m\in D$. By
\eqref{d:eq:rankm}, the only vertex of $D$ that could still be
uncovered is $v_m$. Suppose that $x=v_m$ is uncovered. Then
$b(x)=2m-1$, and the other two uncovered vertices $p,q$ belong
to $H$. By \eqref{d:eq:rankbound}, $n_0+n_3\le e-1$, so $e\ge1$.
If $e=2$ and $n_0=0$, then $p,q\in M(x)$ and $M(x)$ meets every
tiled triangle. Lemma~\ref{d:lem:six} gives $b(p)+b(q)\le4m-2$,
contrary to $p,q\in H$. The only other possibility with $e=2$ is
$n_0=1$ and $n_3=0$, in which case
$b(x)\le2+2(m-2)=2m-2$. Hence $e=1$ and $n_0=n_3=0$.
The identities
\[
 2m-1=1+n_1+2n_2,\qquad n_1+n_2=m-1
\]
now give $n_2=m-1$. In each triangle the unique vertex outside
$M(x)$ can be released by inserting $x$, so it has rank below $m$.
These $m-1$ vertices occupy all ranks below $m$. Thus the two
vertices of each triangle that belong to $M(x)$ both lie in $H$.

Name $p,q$ so that $p\in M(x)$ and $q\notin M(x)$. We will exchange
$q$ for a vertex of $M(x)\cap H$, so that Lemma~\ref{d:lem:six} can
be applied with centre $x$. Since $x$ and $p$ are adjacent,
$b(q,U)\le1$ by \textup{(i)}. Hence
\[
 \sum_{Q\in\PP}b(q,Q)\ge2m-1>2(m-1),
\]
so some $Q\in\PP$ is contained in $M(q)$. Choose $y\in Q\cap M(x)$.
We have just shown that $y\in H$. Insert $q$ into $Q$ and release $y$.
The new uncovered set is $\{x,p,y\}$, with $p,y\in M(x)\cap H$.
The modified triangle retains the other vertex of $Q\cap M(x)$,
and every unchanged triangle still meets $M(x)$. Applying
Lemma~\ref{d:lem:six} to this tiling gives $b(p)+b(y)\le4m-2$,
whereas $b(p)+b(y)\ge4m$. This excludes the last possible uncovered
vertex of $D$.
\end{proof}

\subsection{A structural reduction preserving all-low-degree triangles}

By Lemma~\ref{d:lem:high}, we may start with a near-perfect tiling
$\PP_0$ whose three uncovered vertices lie in $H$. We now seek an
all-low-degree triangle $R$ and an uncovered vertex $u$ such that
$R\subseteq M(u)$. In choosing a tiling with this additional
property, we keep the collection $\BB(\PP_0)$ fixed. Thus, if $\PP_0$
attains the extremal values of $t$ and $\Psi$ from
Section~\ref{sec:notation}, the new tiling attains them as well.
We begin by considering the underlying graph on the three uncovered
vertices.

\begin{lemma}\label{d:lem:underlying}
Let $\PP$ be a near-perfect tiling with $U(\PP)\subseteq H$.
Then the three vertices of $U(\PP)$ cannot be pairwise adjacent.
\end{lemma}

\begin{proof}
Write $U=U(\PP)=\{c,a_1,a_2\}$ and suppose, to the contrary, that
these three vertices are pairwise adjacent. The set $U$ contains no
$T_3$, since such a triangle would complete $\PP$ to a $T_3$-factor.
For each $u\in U$, the other two vertices of $U$ are adjacent.
If both belonged to $M(u)$, criterion~\textup{(i)} of
Section~\ref{sec:notation} would give a $T_3$ on $U$. Hence
$b(u,U)\le1$ for every $u\in U$.

Fix a triangle $Q\in\PP$. We claim that
\[
 b(c,Q)+b(a_1,Q)+b(a_2,Q)\le6.
\]
If one of the three terms is zero, the claim follows since each of
the other two is at most $3$.

Now suppose that all three terms are positive. Apply
Lemma~\ref{d:lem:six} first with centre $c$. By our assumption,
$c$ is adjacent to both $a_1$ and $a_2$, and we are in the case
$b(c,Q)>0$. The lemma therefore gives
\[
 b(a_1,Q)+b(a_2,Q)\le4.
\]
We may also take $a_1$ or $a_2$ as centre, since each is adjacent
to the other two uncovered vertices and has a chosen neighbour in $Q$.
These two applications give, respectively,
\[
 b(c,Q)+b(a_2,Q)\le4
 \qquad\text{and}\qquad
 b(c,Q)+b(a_1,Q)\le4.
\]
Adding the three inequalities counts each of $b(c,Q)$, $b(a_1,Q)$
and $b(a_2,Q)$ twice. Their sum is therefore at most $6$, as claimed.

Finally, each $u\in U$ lies in $H$, so $b(u)\ge2m$. Since
$b(u,U)\le1$, at least $2m-1$ of its chosen neighbours belong to
the triangles of $\PP$. Summing over the three uncovered vertices
and using the claim for each of the $m-1$ tiled triangles, we obtain
\[
 3(2m-1)
 \le \sum_{u\in U}\bigl(b(u)-b(u,U)\bigr)
 = \sum_{Q\in\PP}\sum_{u\in U} b(u,Q)
 \le 6(m-1).
\]
This is impossible, since $3(2m-1)=6m-3>6m-6$.
\end{proof}

\begin{lemma}\label{d:lem:structure}
Suppose that $G$ has no $T_3$-factor, and let $\PP_0$ be a
near-perfect tiling with $U(\PP_0)\subseteq H$. There exist a
near-perfect tiling $\PP$ with $U(\PP)\subseteq H$ and
$\BB(\PP)=\BB(\PP_0)$, a triangle $R\in\BB(\PP)$, and a vertex
$u\in U(\PP)$ such that $R\subseteq M(u)$.
\end{lemma}

\begin{proof}
Among all near-perfect tilings $\PP$ with $U(\PP)\subseteq H$ and
$\BB(\PP)=\BB(\PP_0)$, choose one maximizing the number of edges
in the underlying graph on $U=U(\PP)$. The tiling $\PP_0$ itself
satisfies these conditions. An exchange that inserts a vertex of $H$
and releases a vertex of $H$ keeps all uncovered vertices in $H$.
It also preserves $\BB(\PP)$, since both the old and the new triangle
contain a vertex of $H$ and every other triangle is unchanged.
Thus such an exchange cannot increase the number of edges induced by
the uncovered vertices. 

We distinguish cases according to the underlying graph on $U$.
Since $U\subseteq H$, Lemma~\ref{d:lem:underlying} rules out the
case in which all three pairs of vertices in $U$ are adjacent.
In particular, the three uncovered vertices cannot form a directed
cycle of length three. Thus the underlying graph on $U$ is either
an independent set, a single edge and an isolated vertex, or a path
on three vertices.

\medskip
\noindent\textbf{Case 1. The uncovered set is independent.}
Since $U=U(\PP)$ is independent, the maximum number of edges
induced by the uncovered vertices, among all tilings under
consideration, is zero. We first show that
\[
 \sum_{u\in U} b(u,Q)\le6
\]
for every tiled triangle $Q$ that contains a vertex of $H$.

Fix such a triangle $Q$, choose $y\in Q\cap H$, and let $r$ be the
number of vertices of $U$ adjacent to $y$. If $r=0$, then
$y\notin M(u)$ for every $u\in U$. Thus each $u$ has at most two
chosen neighbours in $Q$, giving the required bound.

Suppose that $r=1$, and let $a_1$ be the unique vertex of $U$
adjacent to $y$. Fix $u\in U\setminus\{a_1\}$. Since $u$ is
nonadjacent to $y$, any chosen neighbour of $u$ in $Q$ must belong
to $Q\setminus\{y\}$. If $b(u,Q)\ge2$, then both vertices of
$Q\setminus\{y\}$ belong to $M(u)$, so we may insert $u$ into $Q$
and release $y$. As $u,y\in H$, the new tiling still has all three
uncovered vertices in $H$ and the same collection of all-low-degree
triangles. Moreover, $a_1$ remains uncovered because $u\ne a_1$.
The new uncovered set therefore contains the edge $a_1y$,
contradicting the maximal value of zero. Hence $b(u,Q)\le1$ for
each of the two vertices $u\in U\setminus\{a_1\}$. Together with
$b(a_1,Q)\le3$, this gives
\[
 \sum_{u\in U} b(u,Q)\le3+1+1=5.
\]

Suppose now that $r\ge2$, and fix an arbitrary $u\in U$.
Since $y$ has at least two neighbours in $U$, it has a neighbour
$w\in U\setminus\{u\}$. Suppose that $b(u,Q)=3$. Then
$Q\subseteq M(u)$, so we may insert $u$ into $Q$ and release $y$.
Since $u,y\in H$, this exchange preserves the collection $\BB(\PP)$
and leaves all three uncovered vertices in $H$. The new uncovered
set is $(U\setminus\{u\})\cup\{y\}$ and hence contains the edge
$yw$. This contradicts the choice of $\PP$, since the original
uncovered set was independent. Thus $b(u,Q)\le2$. As $u$ was
arbitrary, this bound holds for every $u\in U$, giving
$\sum_{u\in U}b(u,Q)\le6$.

Together with the cases $r=0$ and $r=1$, this shows that
$\sum_{u\in U}b(u,Q)\le6$ for every $Q\in\PP$ that meets $H$.

Since $U$ is independent and $U\subseteq H$,
\[
 \sum_{Q\in\PP}\sum_{u\in U}b(u,Q)
 =\sum_{u\in U}b(u)\ge6m>6(m-1).
\]
Thus some $R\in\PP$ satisfies $\sum_{u\in U}b(u,R)\ge7$.
The preceding bound gives $R\subseteq D$, and at least one $u\in U$
has $b(u,R)=3$. This gives $R\subseteq M(u)$.

\medskip
\noindent\textbf{Case 2. The uncovered graph has one edge $a_1a_2$
and an isolated vertex $c$.}
By the choice of $\PP$, one is the maximum number of edges induced
by the uncovered vertices among all near-perfect tilings with
$U(\PP)\subseteq H$ and $\BB(\PP)=\BB(\PP_0)$. Recall that inserting
a vertex of $H$ and releasing another vertex of $H$ preserves both
conditions. Thus, if such an exchange leaves two edges among the
three uncovered vertices, we obtain a contradiction.

For each $Q\in\PP$, put $w_Q=b(a_1,Q)+b(a_2,Q)+2b(c,Q)$.
We show that $w_Q\le9$ and that any triangle attaining equality
has the required properties. Fix $Q\in\PP$. If $b(c,Q)\le1$, then
$w_Q\le3+3+2=8$.

Suppose that $b(c,Q)=2$. Write $Q\cap M(c)=\{r,s\}$ and let $z$
be the third vertex of $Q$. If $z\in M(a_1)\cap M(a_2)$, then
$\{a_1,a_2,z\}$ contains a $T_3$ by criterion~\textup{(ii)}, and
$\{c,r,s\}$ contains a $T_3$ by criterion~\textup{(i)}. These two
triangles cover $U\cup Q$ and hence complete a $T_3$-factor.
Thus $z$ is counted at most once in $b(a_1,Q)+b(a_2,Q)$.
Each of $r$ and $s$ is counted at most twice, so
$b(a_1,Q)+b(a_2,Q)\le2+2+1=5$, and $w_Q\le9$.
If $w_Q=9$, then both $r$ and $s$ belong to $M(a_1)\cap M(a_2)$,
and $z$ belongs to the chosen neighbourhood of exactly one endpoint.
Name that endpoint $a_1$. Thus $Q\subseteq M(a_1)$ and
$Q\cap M(a_2)=\{r,s\}$.

We claim that in this equality case $Q\subseteq D$. If $z\in H$,
we may insert $c$ and release $z$, since $r,s\in M(c)$. The new
uncovered set is $\{a_1,a_2,z\}$. It retains the edge $a_1a_2$ and
also contains the edge $a_1z$, since $z\in M(a_1)$. This contradicts
the maximality of the number of uncovered edges. If instead some
$y\in\{r,s\}$ lies in $H$, we may insert $a_1$ and release $y$,
since $Q\subseteq M(a_1)$. The new uncovered set is $\{a_2,c,y\}$.
As $y\in M(a_2)\cap M(c)$, it contains the two edges $a_2y$ and $cy$,
again a contradiction. Thus $Q\subseteq D$, and $Q\subseteq M(a_1)$
gives the required uncovered vertex.

It remains to consider $b(c,Q)=3$, so $Q\subseteq M(c)$. Suppose
that some $y\in Q$ belongs to $M(a_1)\cap M(a_2)$. Then
$\{a_1,a_2,y\}$ contains a $T_3$ by \textup{(ii)}, while
$\{c\}\cup(Q\setminus\{y\})$ contains a $T_3$ by \textup{(i)}.
This again gives a factor. Hence each vertex of $Q$ belongs to at
most one of $M(a_1)$ and $M(a_2)$, giving
$b(a_1,Q)+b(a_2,Q)\le 3$, and $w_Q\le 9$.
If $w_Q=9$, then each vertex of $Q$ belongs to exactly one of
$M(a_1)$ and $M(a_2)$. Suppose that $y\in Q\cap H$. Since
$Q\subseteq M(c)$, we may insert $c$ and release $y$. The new
uncovered set is $\{a_1,a_2,y\}$. It retains the edge $a_1a_2$,
and it contains a second edge joining $y$ to the endpoint whose
chosen neighbourhood contains $y$. This contradicts maximality.
Hence $Q\subseteq D$, and here $Q\subseteq M(c)$ gives the
required uncovered vertex.

Finally, we show that some triangle attains equality. Since $c$ is
isolated in the uncovered graph, $b(c,U)=0$, and each of $a_1,a_2$
has at most one chosen neighbour in $U$. As $a_1,a_2,c\in H$,
\[
 \sum_{Q\in\PP} w_Q
 = b(a_1)+b(a_2)+2b(c)-b(a_1,U)-b(a_2,U)
 \ge 8m-2>8(m-1).
\]
There are $m-1$ tiled triangles, and each $w_Q$ is an integer at
most $9$. Thus some $R\in\PP$ has $w_R=9$. The equality cases above
give $R\subseteq D$ and $R\subseteq M(u)$ for an uncovered vertex
$u$, as required.

\medskip
\noindent\textbf{Case 3. The uncovered graph is a path $a_1-c-a_2$.}
In this case the maximum number of edges induced by the uncovered
vertices is two. Among all near-perfect tilings $\PP$ with
$U(\PP)\subseteq H$, $\BB(\PP)=\BB(\PP_0)$ and exactly two such
edges, we make a further choice. For each candidate tiling, count
the tiled triangles disjoint from the chosen neighbourhood of the
centre of its uncovered path. Choose $\PP$ to minimize this count.
Write $U=U(\PP)=\{a_1,c,a_2\}$, where $c$ is the centre, and put
\[
 Z=\{Q\in\PP:b(c,Q)=0\},\qquad \nu=|Z|.
\]
For each endpoint $a_i$, also put
\[
 \nu_{a_i}=|\{Q\in\PP:b(a_i,Q)=0\}|\qquad (i=1,2).
\]
Thus $\nu_{a_i}$ is computed in the current tiling $\PP$. 

To see why the endpoint counts matter, consider an exchange that
inserts $a_2$ into a tiled triangle $Q$ and releases a vertex
$y\in Q\cap H$. Suppose that $y\in M(a_1)$. The new uncovered set
is $\{c,a_1,y\}$, with edges $ca_1$ and $a_1y$.
Lemma~\ref{d:lem:underlying} excludes the edge $cy$, so the new
uncovered path has centre $a_1$. If $Q\setminus\{y\}$ still contains
a vertex of $M(a_1)$, then both $Q$ and its replacement meet
$M(a_1)$. All other tiled triangles are unchanged. Hence exactly
$\nu_{a_1}$ triangles of the new tiling are disjoint from the chosen
neighbourhood of its centre. Since the exchange inserts and releases
vertices of $H$, the new tiling still has all three uncovered vertices
in $H$ and the same collection of all-low-degree triangles. By the
minimality of $\nu$, such an exchange is impossible if
$\nu_{a_1}<\nu$. The same argument applies with $a_1$ and $a_2$
interchanged.

We now look for a triangle $Q$ for which any vertex of $Q\cap H$
would give such an exchange. For each $Q\in\PP$, put
$s_Q=b(a_1,Q)+b(a_2,Q)$. Since $a_1$ and $a_2$ are nonadjacent,
each has at most one chosen neighbour in $U$. Both belong to $H$, so
\[
 \sum_{Q\in\PP}s_Q
 =b(a_1)+b(a_2)-b(a_1,U)-b(a_2,U)
 \ge4m-2.
\]
For $Q\notin Z$, Lemma~\ref{d:lem:six} with centre $c$ gives
$s_Q\le4$. For $Q\in Z$, we have $s_Q\le6$. Since
$4m-2>4(m-1)$, some triangle in $Z$ has $s_Q=5$ or $s_Q=6$.

We first show that at least one endpoint has count less than $\nu$.
Subtracting $\sum_{Q\in\PP}s_Q$ from the sum of the preceding
upper bounds gives
\begin{equation}\label{d:eq:deficit}
 \sum_{Q\in\PP\setminus Z}(4-s_Q)+\sum_{Q\in Z}(6-s_Q)
 \le 4(m-1-\nu)+6\nu-(4m-2)=2\nu-2.
\end{equation}
To bound $\nu_{a_1}+\nu_{a_2}$, consider how often a fixed triangle
$Q\in\PP$ is counted in this sum. It is counted once for each
endpoint $a_i$ such that $b(a_i,Q)=0$. In particular, it is counted
twice if both $M(a_1)$ and $M(a_2)$ are disjoint from $Q$.

We compare this number with the contribution of $Q$ to the left-hand
side of~\eqref{d:eq:deficit}, which is $4-s_Q$ if $Q\notin Z$ and
$6-s_Q$ if $Q\in Z$. If exactly one endpoint has no chosen neighbour
in $Q$, then only the other endpoint contributes to $s_Q$. Hence
$s_Q\le3$, and the contribution of $Q$ is at least one. If neither
endpoint has a chosen neighbour in $Q$, then $s_Q=0$, and the
contribution is either $4$ or $6$, in particular at least two.
Finally, if both endpoints have a chosen neighbour in $Q$, then $Q$
is counted zero times in $\nu_{a_1}+\nu_{a_2}$, and its contribution
to the left-hand side of~\eqref{d:eq:deficit} is nonnegative.

Thus each triangle contributes at least as much to the left-hand side
of~\eqref{d:eq:deficit} as it does to $\nu_{a_1}+\nu_{a_2}$.
Summing over all tiled triangles and applying~\eqref{d:eq:deficit},
we obtain
\[
 \nu_{a_1}+\nu_{a_2}
 \le \sum_{Q\in\PP\setminus Z}(4-s_Q)
     +\sum_{Q\in Z}(6-s_Q)
 \le 2\nu-2.
\]
Since the sum of the two endpoint counts is strictly less than
$2\nu$, at least one of them is less than $\nu$. We may therefore
name the endpoints so that $\nu_{a_1}<\nu$.

Suppose first that some $Q\in Z$ has $s_Q=6$. Then
$Q\subseteq M(a_1)\cap M(a_2)$. If $y\in Q\cap H$, we may insert
$a_2$ and release $y$, since $Q\setminus\{y\}\subseteq M(a_2)$.
The released vertex $y$ belongs to $M(a_1)$, and both retained
vertices also belong to $M(a_1)$. Thus the new path has centre
$a_1$ and its count is $\nu_{a_1}<\nu$, as in the comparison above.
This contradiction shows that $Q\subseteq D$. Taking $R=Q$ and
$u=a_1$ gives the assertion.

Suppose now that no triangle in $Z$ has $s_Q=6$. Then some
$Q\in Z$ has $s_Q=5$. On such a triangle one endpoint has three
chosen neighbours and the other has two. Depending on which vertex
we wish to release, we may need either endpoint to become the new
centre. We therefore show that $\nu_{a_2}<\nu$ as well.

Put $\tau=|\{Q\in Z:b(a_2,Q)=0\}|$. Outside $Z$, the bound on
$s_Q$ is $4$, but it drops to $3$ for each of the
$\nu_{a_2}-\tau$ triangles missed by $M(a_2)$. Inside $Z$, the
bound is now $5$, and it drops to $3$ for each of the $\tau$
triangles missed by $M(a_2)$. Consequently,
\[
 \begin{aligned}
 4m-2
 &\le \sum_{Q\in\PP}s_Q\\
 &\le 4(m-1-\nu)-(\nu_{a_2}-\tau)+5\nu-2\tau\\
 &=4m-4+\nu-\nu_{a_2}-\tau.
 \end{aligned}
\]
Thus $\nu_{a_2}\le\nu-2-\tau<\nu$. Both endpoint counts are
therefore less than $\nu$.

Choose $Q\in Z$ with $s_Q=5$. Since both endpoints now have count
less than $\nu$, we may interchange their names so that
$Q\subseteq M(a_1)$ and $Q\cap M(a_2)=\{r,s\}$. Let $z$ be the
third vertex of $Q$. We show that none of $z,r,s$ can lie in $H$.

If $z\in H$, insert $a_2$ and release $z$. This exchange is
possible because $r,s\in M(a_2)$. The new uncovered vertices are
$c,a_1,z$, and the new path has centre $a_1$ because $z\in M(a_1)$.
The modified triangle retains $r,s\in M(a_1)$, so the count for the
new centre is $\nu_{a_1}<\nu$, a contradiction.

If some $y\in\{r,s\}$ lies in $H$, insert $a_1$ and release $y$.
This exchange is possible because $Q\subseteq M(a_1)$. The new
uncovered vertices are $c,a_2,y$, and this time the new path has
centre $a_2$ because $y\in M(a_2)$. The other vertex of $\{r,s\}$
remains in the modified triangle and belongs to $M(a_2)$. Hence
the count for the new centre is $\nu_{a_2}<\nu$, again a
contradiction.

It follows that $Q\subseteq D$. Since $Q\subseteq M(a_1)$, we may
take $R=Q$ and $u=a_1$. This completes the proof.
\end{proof}

\section{Exchange chains in near-perfect tilings}\label{sec:chains}

By Lemma~\ref{d:lem:high}, there exists a near-perfect tiling whose
three uncovered vertices lie in $H$. Among all such tilings, choose
one minimizing $t$, and among those attaining this minimum choose
$\PP_0$ maximizing $\Psi$. Thus $t(\PP_0)=t^*$ and
$\Psi(\PP_0)=\Psi^*$. Applying Lemma~\ref{d:lem:structure} to
$\PP_0$, we obtain a near-perfect tiling $\PP$ with $U(\PP)\subseteq H$,
together with $R\in\BB(\PP)$ and $u\in U(\PP)$ such that
$R\subseteq M(u)$. The lemma also gives $\BB(\PP)=\BB(\PP_0)$.
Since the vertex ranks are fixed, the number of triangles in this
collection and the sum of their maximum ranks are both preserved.
Hence $t(\PP)=t^*$ and $\Psi(\PP)=\Psi^*$.

Write $U(\PP)=\{u,p,q\}$, and let $x$ be the vertex of largest rank
in $R$. Since $R\subseteq M(u)$, we may insert $u$ into $R$ and
release $x$. This preparatory exchange replaces $R$ by the triangle
\[
 C=(R\setminus\{x\})\cup\{u\}
\]
and leaves $x,p,q$ uncovered. The two vertices of $R\setminus\{x\}$
both precede $x$ in the rank order, while $u\in H$.

We keep $C$ intact and $p,q$ uncovered throughout the subsequent
exchange chain. To see why, suppose that we insert $x$ into another
triangle and release a low-degree vertex $y$ of larger rank. The two
vertices of $R\setminus\{x\}$ still lie in $C$ and both precede $y$.
Thus the same rank count that gives an exchange for $x$ applies again
to $y$. We continue until a high-degree vertex is released. At that
point all three uncovered vertices again lie in $H$, and we can
compare the terminal tiling with the extremal tiling $\PP$ chosen
before the preparatory exchange.

\subsection{Extending a prescribed first exchange}
\label{sec:chain-existence}

The following lemma gives the count needed at each step. For the
current uncovered low-degree vertex $x$, we compare the number of
its chosen neighbours in each triangle outside $C$ with the number
of vertices in that triangle that precede $x$.

\begin{lemma}\label{d:lem:count}
Let $\TT$ be a near-perfect tiling with $U(\TT)=\{x,p,q\}$, where
$x\in D$, $p,q\in H$, and $\rk(x)=k$. Suppose that $C\in\TT$
contains one vertex of $H$ and two vertices of rank less than $k$.
For each $Q\in\TT\setminus\{C\}$, put
$c_x(Q)=|\{v\in Q:\rk(v)<k\}|$.
Then some $Q\in\TT\setminus\{C\}$ satisfies
\begin{equation}\label{d:eq:strict}
 b(x,Q)>1+c_x(Q).
\end{equation}
\end{lemma}
\begin{proof}
Suppose that $b(x,Q)\le1+c_x(Q)$ for every $Q\in\TT\setminus\{C\}$.
Put
\[
 a=b(x,\{p,q\}),\qquad j=b(x,C),\qquad
 s=\sum_{Q\in\TT\setminus\{C\}}\bigl(1+c_x(Q)-b(x,Q)\bigr).
\]
Each summand in $s$ is a nonnegative integer. In particular, $s=0$
precisely when $b(x,Q)=1+c_x(Q)$ for every $Q\ne C$.

Of the $k-1$ vertices preceding $x$, exactly two lie in $C$. None
is uncovered, since $p,q\in H$ and $x\in D$. The $m-2$ triangles
outside $C$ therefore contain exactly $k-3$ vertices preceding $x$.
Counting the chosen neighbours of $x$ gives
\begin{equation}\label{d:eq:countidentity}
 b(x)=a+j+(m-2)+(k-3)-s
     =m+k+a+j-5-s.
\end{equation}
Since $C$ contains two vertices preceding $x$ and $x\in D$, we have
$3\le k\le |D|\le m$.

Suppose first that $k<m$. The degree bound $b(x)\ge m+k$ gives
$a+j-s\ge5$. Since $a\le2$, $j\le3$, and $s\ge0$, we must have
$a=2$, $j=3$, and $s=0$. Thus $p,q\in M(x)$ and $C\subseteq M(x)$.
Every triangle $Q\ne C$ also meets $M(x)$, since
$b(x,Q)=1+c_x(Q)\ge1$. Lemma~\ref{d:lem:six} with centre $x$
now gives $b(p)+b(q)\le4m-2$, contrary to $p,q\in H$.

Suppose now that $k=m$. Since $x=v_m\in D$, we have $b(x)=2m-1$,
and \eqref{d:eq:rankm} gives $D\setminus\{x\}=\{v\in V(G):\rk(v)<m\}$.
Consequently, $c_x(Q)=|Q\cap D|$ for every $Q\ne C$. By
\eqref{d:eq:countidentity}, $s=a+j-4$. Since $0\le a\le2$,
$0\le j\le3$, and $s\ge0$, it follows that $a\ge1$ and $s\le1$.

If $a=2$, then $p,q\in M(x)$ and $j\ge2$. If every tiled triangle
meets $M(x)$, Lemma~\ref{d:lem:six} again gives
$b(p)+b(q)\le4m-2$, a contradiction. Otherwise, let $Q$ be a tiled
triangle disjoint from $M(x)$. Since $j\ge2$, we have $Q\ne C$, and
$Q$ contributes $1+c_x(Q)$ to $s$. As $s\le1$, this is the unique
triangle disjoint from $M(x)$ and $c_x(Q)=0$. Hence $Q\subseteq H$.
On the other hand, $x$ is adjacent to both $p,q\in H$, and
$b(x)=2m-1$. Lemma~\ref{d:lem:exception} therefore gives
$Q\subseteq D$, a contradiction.

It remains to consider $a=1$. Then $j=3$ and $s=0$. Name $p,q$ so
that $p\in M(x)$ and $q\notin M(x)$. To apply Lemma~\ref{d:lem:six}
or Lemma~\ref{d:lem:exception} with centre $x$, we seek a tiling in
which both uncovered high-degree vertices belong to $M(x)$. For this
auxiliary exchange we may use any tiled triangle, including $C$.

If both $x$ and $p$ belonged to $M(q)$, their adjacency would give
a $T_3$ on $\{x,p,q\}$ by criterion~\textup{(i)} of
Section~\ref{sec:notation}, completing a $T_3$-factor. Thus
$b(q,\{x,p,q\})\le1$. Since $q\in H$, it follows that
\[
 \sum_{Q\in\TT}b(q,Q)\ge2m-1>2(m-1).
\]
There is therefore a triangle $Q\in\TT$ with $Q\subseteq M(q)$.
If $Q=C$, its high-degree vertex belongs to $M(x)$ because $j=3$.
If $Q\ne C$, then $s=0$ gives $b(x,Q)=1+c_x(Q)=1+|Q\cap D|$,
so at least one vertex of $Q\cap M(x)$ belongs to $H$. In either
case, choose $y\in Q\cap M(x)\cap H$.

Insert $q$ into $Q$ and release $y$. The modified triangle is
$Q'=(Q\setminus\{y\})\cup\{q\}$, and the new uncovered set is
$\{x,p,y\}$, with $p,y\in M(x)\cap H$. Every original triangle
met $M(x)$, since $j=3$ and $s=0$. If $Q'$ also meets $M(x)$,
Lemma~\ref{d:lem:six} applied to the new tiling gives
$b(p)+b(y)\le4m-2$, contrary to $p,y\in H$.

If $Q'$ is disjoint from $M(x)$, then $Q\cap M(x)=\{y\}$. In
particular, $Q\ne C$, and $1=b(x,Q)=1+c_x(Q)$ implies that
$Q\subseteq H$. Since $q\in H$, we also have $Q'\subseteq H$.
But $Q'$ is the unique triangle of the new tiling disjoint from
$M(x)$, the vertices $p,y\in H$ are both adjacent to $x$, and
$b(x)=2m-1$. Lemma~\ref{d:lem:exception} gives $Q'\subseteq D$,
the final contradiction.
\end{proof}

\begin{corollary}\label{d:cor:chain}
Under the hypotheses of Lemma~\ref{d:lem:count}, there is a
rank-increasing exchange that inserts $x$ into a triangle other
than $C$. Every prescribed such exchange is the first step of a
finite chain in which $C$ remains intact, $p,q$ remain uncovered,
and each step releases a vertex of larger rank than the vertex
inserted. The chain ends when a vertex of $H$ is first released.
\end{corollary}

\begin{proof}
Choose $Q\in\TT\setminus\{C\}$ satisfying \eqref{d:eq:strict}.
Then $b(x,Q)\ge2$. If $b(x,Q)=2$, we have $c_x(Q)=0$, so the
unique vertex of $Q$ outside $M(x)$ has rank greater than $k$
and can be released. If $b(x,Q)=3$, then $c_x(Q)\le1$. In this
case any vertex of $Q$ can be released, and at least two of them
have rank greater than $k$. This proves the existence of a
rank-increasing exchange outside $C$.

Now prescribe any rank-increasing exchange that inserts $x$ into
a triangle other than $C$. If it releases a vertex of $H$, that
exchange alone gives the required chain. Suppose instead that it
releases a vertex $y\in D$. The uncovered set is now $\{y,p,q\}$.
Since $C$ is unchanged and $\rk(y)>\rk(x)$, the two vertices of
$C$ that precede $x$ also precede $y$. Thus
Lemma~\ref{d:lem:count} applies to the new tiling with $y$ in
place of $x$, and the first part of this proof gives a further
rank-increasing exchange outside $C$.

At each step we choose the triangle for the exchange outside $C$.
If the released vertex $y$ lies in $D$, then $p,q$ are still
uncovered, and the two lower-ranked vertices of $C$ still precede
$y$. Thus Lemma~\ref{d:lem:count} applies again, and the first
part of the proof gives another rank-increasing exchange outside
$C$. Hence the chain cannot end at a vertex of $D$.

On the other hand, starting from rank $k$, at most $|D|-k$
exchanges can release vertices of $D$, since their ranks increase
strictly and are at most $|D|$. A vertex of $H$ is therefore
released within $|D|-k+1$ exchanges. We stop at the first such
exchange.
\end{proof}

\subsection{The ranks of the retained vertices}\label{sec:potential}

Let $\TT$ be the tiling obtained from the extremal tiling $\PP$ by
the preparatory exchange, with $U(\TT)=\{x,p,q\}$ and
$C=(R\setminus\{x\})\cup\{u\}$. By Corollary~\ref{d:cor:chain},
we may prescribe any rank-increasing exchange that inserts $x$ into
a triangle other than $C$ and extend it to a chain ending when a
high-degree vertex is first released. Since $p$ and $q$ remain
uncovered throughout, all three uncovered vertices of the terminal
tiling lie in $H$. We now compare this terminal tiling with $\PP$
to determine which two vertices the prescribed first exchange can
retain. To make the comparison, recall that the preparatory exchange
removed exactly one triangle, $R$, from $\BB(\PP)$. Its contribution
to $\Psi(\PP)$ was $\rk(x)$, the maximum rank in $R$. Thus $\TT$
has $t^*-1$ all-low-degree triangles, and
$\Psi(\TT)+\rk(x)=\Psi(\PP)=\Psi^*$.

To see why we continue to track this sum, consider an intermediate
exchange that inserts a low-degree vertex $z$ and releases a
low-degree vertex $y$ with $\rk(y)>\rk(z)$. Suppose for the moment
that both retained vertices precede $z$ in the rank order. Then the
old and new triangles are both all-low-degree. The maximum rank in
the triangle drops from $\rk(y)$ to $\rk(z)$, while the rank of the
uncovered vertex rises from $\rk(z)$ to $\rk(y)$. These two changes
cancel exactly. The following lemma shows that the comparison with
the extremal tiling $\PP$ forces this ordering of the retained
vertices at every step, including the final exchange.

\begin{lemma}\label{lem:abstract-rigidity}
Let $\TT$ be a near-perfect tiling with $U(\TT)=\{x,p,q\}$, where
$x\in D$ and $p,q\in H$, and suppose that
\begin{equation}\label{eq:abstract-balance}
 t(\TT)=t^*-1,\qquad \Psi(\TT)+\rk(x)=\Psi^*.
\end{equation}
Consider any nonempty finite chain of rank-increasing exchanges
starting from $\TT$ that keeps $p,q$ uncovered and ends when a
vertex of $H$ is first released. At any step of the chain, let $z$
be the current uncovered vertex other than $p,q$, let $Q$ be the
triangle into which $z$ is inserted, and let $y$ be the vertex
released from $Q$. Then
\[
 \max_{v\in Q\setminus\{y\}}\rk(v)<\rk(z)<\rk(y).
\]
\end{lemma}

\begin{proof}
Write $\TT_0=\TT$ and $x_0=x$. Let $\ell\ge1$ be the length of the
chain. For $0\le j\le\ell$, let $\TT_j$ be the tiling after $j$
exchanges, write $U(\TT_j)=\{x_j,p,q\}$, and put
$\alpha_j=\rk(x_j)$. Thus $x_0,\ldots,x_{\ell-1}\in D$,
$x_\ell\in H$, and $\alpha_0<\cdots<\alpha_\ell$.

For $0\le j<\ell$, the exchange from $\TT_j$ to $\TT_{j+1}$
inserts $x_j$ into a triangle $Q_j$ and releases $x_{j+1}$. Write
\[
 S_j=Q_j\setminus\{x_{j+1}\},\qquad
 Q'_j=S_j\cup\{x_j\},\qquad
 \beta_j=\max_{v\in S_j}\rk(v).
\]
Thus $S_j$ consists of the two retained vertices, and we must show
that $\beta_j<\alpha_j$ for every $j<\ell$. While $x_j$ lies in
$D$, put
\[
 F_j=\Psi(\TT_j)+\alpha_j \qquad (0\le j<\ell).
\]
By \eqref{eq:abstract-balance}, $F_0=\Psi^*$.

Consider first an intermediate exchange, so that $j<\ell-1$ and
both $x_j$ and $x_{j+1}$ lie in $D$. If $Q_j$ contains a vertex of
$H$, that vertex is retained in $S_j$. Hence neither $Q_j$ nor
$Q'_j$ contributes to $\Psi$, and the exchange preserves both $t$
and $\Psi$. It follows that
\begin{equation}\label{eq:strict-increment}
 F_{j+1}-F_j=\alpha_{j+1}-\alpha_j>0.
\end{equation}

If $Q_j\subseteq D$, then $Q'_j\subseteq D$ as well, so again the
exchange preserves $t$. The contribution of the changed triangle
to $\Psi$ is $\max\{\beta_j,\alpha_{j+1}\}$ before the exchange and
$\max\{\beta_j,\alpha_j\}$ afterwards. All other triangles are
unchanged. Therefore
\begin{align}
 F_{j+1}-F_j
 &=\max\{\beta_j,\alpha_j\}-\max\{\beta_j,\alpha_{j+1}\}
      +\alpha_{j+1}-\alpha_j \notag\\
 &=\max\{\beta_j-\alpha_j,0\}
      -\max\{\beta_j-\alpha_{j+1},0\}\ge0.
 \label{eq:weak-increment}
\end{align}
The last inequality follows from $\alpha_{j+1}>\alpha_j$. If
$\beta_j>\alpha_j$, the first maximum in the last line is strictly
larger than the second. If $\beta_j<\alpha_j$, both maxima are
zero. Since the vertices have distinct ranks, the increment in
\eqref{eq:weak-increment} is zero precisely when
\begin{equation}\label{eq:equality-condition}
 \rk(v)<\alpha_j\qquad\text{for every }v\in S_j.
\end{equation}

Now consider the final exchange. Every intermediate exchange
preserved $t$, so $t(\TT_{\ell-1})=t^*-1$. The final exchange
releases $x_\ell\in H$, leaving all three uncovered vertices in
$H$. By the definition of $t^*$, we must have $t(\TT_\ell)\ge t^*$.
The old triangle $Q_{\ell-1}$ contains $x_\ell\in H$, and only this
triangle changes. Its replacement $Q'_{\ell-1}$ must therefore be
all-low-degree, giving $t(\TT_\ell)=t^*$. The only new contribution
to $\Psi$ is the maximum rank in $Q'_{\ell-1}$, so
\begin{equation}\label{eq:terminal-increment}
 \Psi(\TT_\ell)-F_{\ell-1}
 =\max\{\beta_{\ell-1},\alpha_{\ell-1}\}-\alpha_{\ell-1}\ge0.
\end{equation}
This difference is zero precisely when
$\beta_{\ell-1}<\alpha_{\ell-1}$.

We can now compare the terminal tiling with the extremal tiling
$\PP$ chosen before the preparatory exchange. Since
$U(\TT_\ell)\subseteq H$ and $t(\TT_\ell)=t^*$, the definition of
$\Psi^*$ gives
\[
 \Psi(\TT_\ell)\le\Psi(\PP)=\Psi^*=F_0.
\]
On the other hand, adding the intermediate increments and the final
difference gives
\begin{equation}\label{eq:telescope}
 \Psi(\TT_\ell)-F_0
 =\sum_{j=0}^{\ell-2}(F_{j+1}-F_j)
   +\bigl(\Psi(\TT_\ell)-F_{\ell-1}\bigr).
\end{equation}
Every term on the right is nonnegative by
\eqref{eq:strict-increment}, \eqref{eq:weak-increment}, and
\eqref{eq:terminal-increment}. The upper bound
$\Psi(\TT_\ell)\le F_0$ forces every one of these terms to be zero.
This also holds when $\ell=1$, in which case only the final
difference occurs.

In particular, \eqref{eq:strict-increment} excludes any intermediate
exchange whose triangle contains a vertex of $H$. For every
intermediate exchange, \eqref{eq:equality-condition} now gives
$\beta_j<\alpha_j$. Equality in \eqref{eq:terminal-increment} gives
the same conclusion for the final exchange. Thus at every step both
retained vertices precede the inserted vertex.
\end{proof}

In the proof of Theorem~\ref{thm:intro-transitive-factor}, we will use
\eqref{d:eq:strict} to choose the first exchange. We therefore
record the restriction that Lemma~\ref{lem:abstract-rigidity}
imposes on the two vertices retained by any prescribed
rank-increasing first exchange outside $C$.

\begin{proposition}\label{d:prop:rigid}
Suppose that $\TT,x,p,q,C$ satisfy the hypotheses of
Lemma~\ref{d:lem:count} and that
\[
 t(\TT)=t^*-1,\qquad \Psi(\TT)+\rk(x)=\Psi^*.
\]
Let $Q\in\TT\setminus\{C\}$ and $y\in Q$. If
$Q\setminus\{y\}\subseteq M(x)$ and $\rk(y)>\rk(x)$, then
\[
 \rk(v)<\rk(x)\qquad\text{for each }v\in Q\setminus\{y\}.
\]
\end{proposition}

\begin{proof}
Since the two vertices of $Q\setminus\{y\}$ are adjacent and belong
to $M(x)$, we may insert $x$ into $Q$ and release $y$. This exchange
increases the rank. By Corollary~\ref{d:cor:chain}, we may prescribe
it as the first step of a chain that keeps $p,q$ uncovered and ends
when a vertex of $H$ is first released. The assumed equalities give
\eqref{eq:abstract-balance}, so Lemma~\ref{lem:abstract-rigidity}
applies to this chain. At its first step, the inserted vertex is $x$
and the retained vertices are precisely the two vertices of
$Q\setminus\{y\}$. Both therefore have rank less than $\rk(x)$.
\end{proof}

\subsection{Proof of Theorem~\ref{thm:intro-transitive-factor}}\label{sec:completion}

Recall the near-perfect tiling $\PP$ chosen at the beginning of
this section. Its three uncovered vertices lie in $H$, and
$t(\PP)=t^*$ and $\Psi(\PP)=\Psi^*$. By our choice of $\PP$ using
Lemma~\ref{d:lem:structure}, there exist $R\in\BB(\PP)$ and
$u\in U(\PP)$ such that $R\subseteq M(u)$. Write
$U(\PP)=\{u,p,q\}$, let $x$ be the vertex of largest rank in $R$,
and put $k=\rk(x)$.

Insert $u$ into $R$ and release $x$. Denote the resulting tiling
by $\TT$ and the new triangle by $C=(R\setminus\{x\})\cup\{u\}$.
Then $U(\TT)=\{x,p,q\}$, where $x\in D$ and $p,q\in H$. The
triangle $C$ contains the high-degree vertex $u$ and two vertices
of rank less than $k$. Moreover, $\BB(\TT)=\BB(\PP)\setminus\{R\}$.
Since the contribution of $R$ to $\Psi(\PP)$ was $k$, we have
\[
 t(\TT)=t^*-1,\qquad \Psi(\TT)+k=\Psi^*.
\]
Thus $\TT,x,p,q,C$ satisfy the hypotheses of both
Lemma~\ref{d:lem:count} and Proposition~\ref{d:prop:rigid}.

We now use Lemma~\ref{d:lem:count} to choose a first exchange that
releases a vertex of rank greater than $k$ and also retains a vertex
of rank greater than $k$. Choose $Q\in\TT\setminus\{C\}$ satisfying
\eqref{d:eq:strict}. Recall that $b(x,Q)=|Q\cap M(x)|$ and that
$c_x(Q)$ counts the vertices of $Q$ of rank less than $k$.
Since $|Q|=3$ and both counts are integers, \eqref{d:eq:strict}
is equivalent to
\[
 |Q\setminus M(x)|+c_x(Q)\le1.
\]

Suppose first that $Q$ contains a vertex outside $M(x)$. The
inequality shows that there is exactly one such vertex, say $y$,
and that $c_x(Q)=0$. Since $x\notin Q$ and vertex ranks are
distinct, all three vertices of $Q$ have rank greater than $k$.
The two vertices of $Q\setminus\{y\}$ belong to $M(x)$, so we may
insert $x$ and release $y$. This exchange increases the rank and
retains two vertices of rank greater than $k$.

Suppose instead that $Q\subseteq M(x)$. Then $c_x(Q)\le1$, so
there are distinct vertices $y,z\in Q$ with
$\rk(y)>k$ and $\rk(z)>k$. Since every vertex of $Q$ belongs to
$M(x)$, we may insert $x$ and choose $y$ as the vertex to release.
This exchange increases the rank and leaves $z$ in the triangle.

In either case, we have chosen $Q\ne C$ and $y\in Q$ with
$Q\setminus\{y\}\subseteq M(x)$ and $\rk(y)>k$, while at least
one vertex of $Q\setminus\{y\}$ has rank greater than $k$.
Proposition~\ref{d:prop:rigid}, applied to this very exchange,
gives $\rk(v)<k$ for both vertices $v\in Q\setminus\{y\}$.
This contradiction rules out a counterexample to the fixed-direction
assertion.

Finally, consider the subdigraph obtained from the original digraph
$G_0$ by the deletion in Section~\ref{sec:fixed-directions}. At each vertex
$v$, its chosen degree in this subdigraph equals $d^*_{G_0}(v)$.
The fixed-direction assertion therefore gives a $T_3$-factor in the
subdigraph, and the same factor lies in $G_0$. This proves
Theorem~\ref{thm:intro-transitive-factor}. The reduction in Section~\ref{sec:directed-tilings} then gives
Theorem~\ref{thm:intro-triangle-factor}.

\section{Concluding remarks}\label{sec:conclusion}

Theorem~\ref{thm:intro-triangle-factor} settles the
triangle case of Conjecture~\ref{conj:intro-bkt}
for every \(m\ge1\). The same bounds on the dominant
degrees suffice for a transitive triangle factor in
a digraph, by Theorem~\ref{thm:intro-transitive-factor}.

The key to the proof is that we can prescribe the
first exchange. The count in Lemma~\ref{d:lem:count}
lets us choose a rank-increasing exchange that
retains a vertex of higher rank than the inserted
vertex. By Corollary~\ref{d:cor:chain}, this exchange
extends to a chain ending with the release of a
high-degree vertex. Comparing the terminal tiling
with the original extremal tiling forces both
vertices retained in the first exchange to have
lower rank than the inserted vertex
(Proposition~\ref{d:prop:rigid}), a contradiction.

\paragraph*{Larger cliques.}
Can the exchange argument be extended to prove
Conjecture~\ref{conj:intro-bkt} for \(r\ge4\)?
One can also ask whether the same bounds on the
dominant degree sequence guarantee a \(T_r\)-factor
in a digraph.

The rank comparison in the proof of
Lemma~\ref{lem:abstract-rigidity} depends on the
retained vertices only through their maximum rank.
Under analogous extremality and balance assumptions,
it applies to single-vertex exchanges in larger tiles.
The challenge is to find a suitable initial tiling,
force a first exchange that retains a vertex of
higher rank than the inserted vertex, and extend
that exchange to a chain ending with the release
of a high-degree vertex.

\paragraph*{An algorithmic question.}
Each chain in Corollary~\ref{d:cor:chain} has length
at most \(|D|\), since the ranks of the inserted
low-degree vertices increase strictly. The proof,
however, starts from a tiling chosen by a global
extremal argument in an arc-maximal counterexample.
Can these exchanges be used to find, in polynomial
time, a triangle factor in every graph satisfying
the hypotheses of
Theorem~\ref{thm:intro-triangle-factor}?

\section*{AI Declaration}

We used ChatGPT (OpenAI, GPT-5.6 Sol) in developing
the proof. The model suggested a structural approach
to the triangle factor problem after we had explored
the absorbing method. We subsequently asked it to seek
a proof of the corresponding result for digraphs.

The model helped formulate and prove
Lemmas~\ref{d:lem:six}, \ref{d:lem:exception}
and~\ref{d:lem:structure}.
For Lemma~\ref{d:lem:high}, we proposed the argument
and the model carried out the calculations.
We proved Lemmas~\ref{d:lem:underlying}
and~\ref{d:lem:count}.

The model suggested using a potential function.
We worked out how to apply it to compare the terminal
tiling of an exchange chain with the original extremal
tiling. Following our approach, the model produced
the proof of Lemma~\ref{lem:abstract-rigidity}
and extended the argument to
Proposition~\ref{d:prop:rigid}.
We completed the proof of the main theorem in
Section~\ref{sec:completion}.

We used GPT-6.2 Astra Ultra to help check the mathematical
arguments throughout the manuscript and to assist
in drafting and revising parts of the abstract,
the introduction and the concluding remarks.
We verified all mathematical arguments and take
full responsibility for the final manuscript.

\section*{Acknowledgement}

The authors are grateful to Professor~Guanghui Wang for carefully
reading the manuscript and for valuable comments and
suggestions that helped improve the paper.

\end{document}